\documentclass[11pt]{amsart}

\usepackage{amsmath,amssymb,amsthm}
\usepackage{enumitem}
\usepackage[margin=1.15in]{geometry}
\usepackage[colorlinks=true,linkcolor=blue,citecolor=blue,urlcolor=blue]{hyperref}

\newtheorem{theorem}{Theorem}[section]
\newtheorem{proposition}[theorem]{Proposition}
\newtheorem{lemma}[theorem]{Lemma}
\newtheorem{corollary}[theorem]{Corollary}

\newtheorem*{maintheorem}{Main Theorem}
\theoremstyle{definition}
\newtheorem{definition}[theorem]{Definition}

\theoremstyle{remark}
\newtheorem{remark}[theorem]{Remark}

\numberwithin{equation}{section}

\newcommand{\K}{\mathcal{K}}
\newcommand{\Z}{\mathbb{Z}}
\newcommand{\R}{\mathbb{R}}
\newcommand{\sd}{\operatorname{sd}}
\newcommand{\colim}{\operatorname*{colim}}
\newcommand{\Hom}{\operatorname{Hom}}
\newcommand{\id}{\mathrm{id}}
\newcommand{\diam}{\operatorname{diam}}
\newcommand{\interior}{\operatorname{int}}
\newcommand{\PC}{PC_\Gamma}
\newcommand{\CG}{C_\Gamma}
\newcommand{\HG}{H_\Gamma}
\newcommand{\tr}{\pitchfork}
\newcommand{\CK}{\mathcal{C}^{\K}}
\newcommand{\pr}{\mathrm{pr}}

\begin{document}

\title[Geometric cochains and cubical cochains]{Geometric cochains and cubical cochains:\\ on a conjecture of Friedman,\\ Medina-Mardones and Sinha}

\author{Hao Yu}
\address{Independent researcher, Beijing, China}
\email{dustless2014@163.com}

\subjclass[2020]{Primary 57R19, 55N35; Secondary 55N10, 57R35}
\keywords{Geometric cochains, cubical cochains, manifolds with corners, parametric transversality, smooth cubulation, Mayer--Vietoris sequence}

\date{}

\begin{abstract}
Let $M$ be a second countable smooth manifold without boundary and let $X$ be a smooth cubulation of $M$. Friedman, Medina-Mardones and Sinha constructed an intersection map $I$ from the cohomology of geometric cochains transverse to $X$ to the cubical cohomology of $X$; they proved that $I$ is surjective, and an isomorphism in degree $i$ when $H^i(M)$ is finitely generated, and they conjectured that $I$ is always an isomorphism. We prove this conjecture: $I$ is an isomorphism in all degrees, with no compactness or finite generation hypothesis. The proof makes $I$ natural over open subsets by passing to the colimit over all iterated central subdivisions of $X$, establishes a parametric moving lemma for the countable, non-locally-finite family of all subdivided cubes, and then concludes by Mayer--Vietoris and a Bredon-type induction over open sets. The argument does not use the Kreck--Singhof uniqueness theorem.
\end{abstract}

\maketitle
\tableofcontents
%======================================================================
\section{Introduction}\label{sec:intro}
%======================================================================

Geometric cohomology, as developed by Friedman, Medina-Mardones and Sinha in \cite{FMMS} (see also \cite{FMMS26}), models the integral cohomology of a smooth manifold $M$ by proper co-oriented smooth maps $r_W\colon W\to M$ from manifolds with corners, graded by codimension, with coboundary given by restriction to the boundary and with ``trivial'' and ``degenerate'' maps declared to be zero. Building on Lipyanskiy's geometric homology \cite{Lip14} and on Kreck's stratifold theory \cite{Kre10}, they develop this theory in great generality and detail, including co-orientation conventions for fiber products, functoriality, Mayer--Vietoris sequences, partially defined cochain products, and comparison with singular theory.

One of the central constructions of \cite[Section~6]{FMMS} is a direct, geometric comparison between geometric cohomology and cubical cohomology. Fix a smooth cubulation $h\colon |X|\to M$. A geometric cochain represented by $r_W\colon W\to M$ that is transverse to every cube of $X$ can be intersected with the cubes of complementary dimension, and counting intersection points with sign gives a cubical cochain. This is the intersection map
\[
I\colon C^*_{\Gamma\tr X}(M)\longrightarrow K^*(X),\qquad I(W)(F)=a(W\times_M F)
\]
of \cite[Definition~6.15]{FMMS}, where $a$ denotes the augmentation (signed count of points) \cite[Definition~6.11]{FMMS}. By \cite[Proposition~6.16]{FMMS} it is a chain map, and by \cite[Theorem~6.7]{FMMS} the subcomplex $C^*_{\Gamma\tr X}(M)$ computes geometric cohomology. The main comparison result is:

\begin{theorem}[{\cite[Theorem~6.19]{FMMS}}]
If $M$ is a manifold without boundary cubulated by $X$, then $I\colon H^i_{\Gamma\tr X}(M)\to H^i(X)$ is surjective; if in addition $H^i(M)$ is finitely generated, it is an isomorphism.
\end{theorem}

Just after the statement of Theorem~6.19, on page~132 of \cite{FMMS}, the authors write: ``We conjecture that $I$ is always an isomorphism'', adding that they have not been able to demonstrate this; the conjecture is restated just after the proof of Theorem~6.19, on page~141. The proof of \cite[Theorem~6.19]{FMMS} constructs a right inverse of $I$ on cohomology by pushing the dual cells of the central subdivision into transverse position \cite[Lemma~6.26]{FMMS}, and then uses the abstract isomorphism $H^i_\Gamma(M)\cong H^i(M;\Z)$, which rests on the Kreck--Singhof uniqueness theorem \cite{KS10} (see \cite[Theorem~5.42]{FMMS}), together with the fact that a surjection between isomorphic finitely generated abelian groups is an isomorphism \cite[Lemma~6.27]{FMMS}. Without finite generation this last step is not available.

\subsection{The result}
Throughout, manifolds are smooth, Hausdorff and second countable, as in \cite[Section~2]{FMMS}; in particular $M$ (of dimension $m$) need not be compact, orientable or of finite type.

\begin{maintheorem}
Let $M$ be a smooth manifold without boundary and let $h\colon |X|\to M$ be a smooth cubulation. Then the intersection map
\[
I\colon H^i_{\Gamma\tr X}(M)\longrightarrow H^i(X)
\]
is an isomorphism for every $i$. Consequently the composite $I\colon H^*_\Gamma(M)\to H^*(X)$ of \cite[Remark~6.20]{FMMS} is an isomorphism.
\end{maintheorem}

This proves the conjecture of \cite{FMMS}. As a by-product we obtain, for every open $U\subset M$, an isomorphism between $H^*_\Gamma(U)$ and the cohomology of a cochain complex built from the cubes of iterated subdivisions of $X$ lying in $U$ (Theorem~\ref{thm:allopen}); this isomorphism is natural with respect to inclusions of open sets.

\subsection{Strategy}
The obstacle to a Mayer--Vietoris argument for $I$ is that $I$ is not natural with respect to open subsets: an open set $U\subset M$ is not a union of cubes of $X$. We remove this obstacle by working with all iterated central subdivisions $X_n=\sd^nX$ at once. After recalling the relevant conventions in Section~\ref{sec:conv}, the proof proceeds in five steps:

\begin{enumerate}[leftmargin=*]
\item \emph{Combinatorial side} (Section~\ref{sec:comb}). For $U\subset M$ open, let $X_n(U)$ be the subcomplex of cubes of $X_n$ contained in $U$, and let $\CK_*(U)=\colim_n K_*(X_n(U))$ along the subdivision maps. Its dual $D^*(U)$ has cohomology abstractly isomorphic to $H^*(U;\Z)$, and in the colimit the Mayer--Vietoris sequence comes from a \emph{strict} short exact sequence of chain complexes.
\item \emph{Geometric side} (Section~\ref{sec:transverse}). We need geometric cochains on $U$ transverse to every cube of every $X_n$ lying in $U$. This family $\K_U$ is countable but not locally finite, and the stability step in the proof of \cite[Proposition~6.8]{FMMS} does not apply to it. We replace that proposition by a parametric moving lemma (Proposition~\ref{prop:moving}) which needs no stability, and deduce that $\K_U$-transverse cochains compute $H^*_\Gamma(U)$ for every open $U$ (Theorem~\ref{thm:transverse-qi}).
\item \emph{Naturality} (Section~\ref{sec:I}). The intersection maps $I_U$ into $D^*(U)$ commute with restriction and with subdivision, giving a natural transformation $\tau\colon H^*_\Gamma(-)\Rightarrow H^*(D^*(-))$ on open subsets of $M$.
\item \emph{Mayer--Vietoris} (Section~\ref{sec:MV}). After choosing the separating function carefully, the cut pieces $W^\pm$, $W^0$ of a transverse cocycle are again transverse (Lemmas~\ref{lem:cut-transverse} and~\ref{lem:choose-phi}), and $\tau$ intertwines the connecting homomorphism of \cite[Theorem~5.40]{FMMS} with that of the strict sequence up to a global sign $-1$ (Proposition~\ref{prop:ladder}).
\item \emph{Induction} (Sections~\ref{sec:base}--\ref{sec:main}). $\tau_U$ is an isomorphism when $U\cong\R^m$ and is compatible with disjoint unions; a Bredon-type induction over open sets (Lemma~\ref{lem:bredon}) then shows that $\tau_M$ is an isomorphism, and projecting to level~$0$ gives the Main Theorem.
\end{enumerate}

\subsection{Relation to \cite{FMMS}}
We work throughout within the foundational framework of \cite{FMMS}: we use their theory of transversality, co-oriented maps and fiber products for manifolds with corners \cite[Sections~2--3]{FMMS}, the definition of the geometric cochain complex $\CG^*(-)$ and its cutting operations along functions on the target \cite[Section~4]{FMMS}, covariant functoriality, homotopies and the Mayer--Vietoris sequence \cite[Section~5]{FMMS}, as well as the basic notions of cubical complexes, central subdivision and the intersection pairing \cite[Sections~6.1--6.6]{FMMS}. All numbered citations to \cite{FMMS} refer to version~3 of the preprint (arXiv:2212.07482v3) and are given at each point of use.

To avoid any appearance of circularity, we emphasize what is \emph{not} used: our argument is independent of the comparison with singular cohomology \cite[Theorem~5.42]{FMMS} (and hence of the Kreck--Singhof uniqueness theorem \cite{KS10}), of the dual-cell surjectivity argument \cite[Theorem~6.19 and Lemmas~6.26--6.27]{FMMS}, and of the stability part of \cite[Proposition~6.8]{FMMS} (replaced by Proposition~\ref{prop:moving}). The one result of \cite{FMMS} for which we provide an independent proof is \cite[Proposition~5.36]{FMMS}, the independence of the Mayer--Vietoris connecting homomorphism from the choice of separating function. Because our Mayer--Vietoris comparison (Proposition~\ref{prop:ladder}) relies essentially on choosing a separating function adapted to $\K$, we include in Appendix~\ref{app:536} a short, self-contained proof of this independence: joining the two separating functions by a smooth linear homotopy and cutting on the target $M\times\R$ allows \cite[Corollary~4.55]{FMMS} to be applied directly, avoiding Urysohn-type smoothing constructions.

\subsection*{Acknowledgements}
The author thanks Greg Friedman, Anibal Medina-Mardones and Dev Sinha for their monograph \cite{FMMS}, whose careful foundations make the arguments below possible.

\emph{Use of generative AI.} The author used Claude to check the validity of proofs, to draft additional proof sketches for steps specified by the author, and to edit the text and the \LaTeX{} source. However, the overall ideas and details of the methods are the author's. The author directed this use, reviewed and verified all output, and takes full responsibility for the content of the paper.

%======================================================================
\section{Conventions and recollections}\label{sec:conv}
%======================================================================

We follow the conventions of \cite{FMMS} without change; here we only fix notation. Throughout, $M$ denotes a smooth manifold of dimension $m$ without boundary.

\subsection{Manifolds with corners and transversality}
Manifolds with corners are as in \cite[Section~2]{FMMS}; $S^k(W)$ denotes the depth-$k$ stratum of $W$ (a manifold without boundary) and $\partial^kW$ the $k$-fold boundary with its immersion $i_{\partial^k}\colon \partial^kW\to W$. Two smooth maps $f\colon V\to N$ and $g\colon E\to N$ into a manifold without boundary are \emph{transverse} \cite[Definition~2.12]{FMMS} if for all $x\in S^j(V)$, $y\in S^k(E)$ with $f(x)=g(y)=z$,
\[
Df(T_xS^j(V))+Dg(T_yS^k(E))=T_zN.
\]
By \cite[Lemma~2.15]{FMMS} and its proof, the strata of $\partial^kW$ are carried by the immersion $i_{\partial^k}$ onto strata of $W$ by local diffeomorphisms. Consequently, if $r_W$ is transverse to $g$, then so is $r_W\circ i_{\partial^k}$ for every $k$; we use this repeatedly in the form ``boundary pieces of transverse maps are transverse''. If $f$ and $g$ are transverse, $V\times_NE$ is a manifold with corners with strata $S^i(V\times_NE)=\bigsqcup_{k+\ell=i}S^k(V)\times_NS^\ell(E)$ \cite[Theorem~2.28]{FMMS}.

\subsection{Geometric cochains}
For a manifold without boundary $N$, $\PC^*(N)$ is the set of (isomorphism classes of) proper co-oriented smooth maps $r_W\colon W\to N$ from manifolds with corners, graded by $\dim N-\dim W$, and $Q^*(N)\subset \PC^*(N)$ consists of disjoint unions of trivial and degenerate ones \cite[Definitions~4.11--4.13]{FMMS}. The geometric cochain complex $\CG^*(N)$ is $\PC^*(N)$ modulo the relation $V\sim W\iff V\sqcup -W\in Q^*(N)$, with differential $\partial$ given by the boundary with its boundary co-orientation \cite[Definition~3.24]{FMMS} (inward normal; cf.\ footnote~12 of \cite{FMMS}); $W$ represents $0$ if and only if $W\in Q^*(N)$ \cite[Lemma~4.22]{FMMS}. Compact oriented maps $r_E\colon E\to N$ form the prechains $PC^\Gamma_*(N)$. We write $\HG^*(N)$ for the cohomology of $\CG^*(N)$.

Recall \cite[Definition~4.2]{FMMS} that a co-oriented manifold $r_T\colon T\to N$ over $N$ is \emph{trivial} if there is a co-orientation-reversing diffeomorphism $\rho\colon T\to T$ with $r_T\rho=r_T$, has \emph{small rank} if $Dr_T$ has rank $<\dim T$ everywhere, and is \emph{degenerate} if it has small rank and $\partial T$ is the disjoint union of a trivial and a small rank manifold over $N$; none of these notions involves properness, and each is preserved by reversing the co-orientation. We shall use freely the following observation from the proof of \cite[Theorem~5.40]{FMMS}: if $A\subset B$ are open and $r_W\colon W\to A$ is trivial or degenerate as a map to $A$, then it is so as a map to $B$; i.e.\ membership in $Q$ does not depend on enlarging the target (this is also the case $f=$ inclusion of Lemma~\ref{lem:Q-stable}(a) below). We also need the arguments of \cite[Lemmas~5.1 and~5.7]{FMMS} for co-oriented maps that are not proper, and with $\R$ in place of $I$; as this is not stated in \cite{FMMS}, we record it.

\begin{lemma}\label{lem:Q-stable}
Let $N$, $N'$ be manifolds without boundary and $r_T\colon T\to N$ a co-oriented manifold over $N$, not necessarily proper.
\begin{enumerate}[label=(\alph*)]
\item Let $f\colon N\to N'$ be a smooth co-oriented map, and co-orient $f r_T$ by composition. If $T$ is trivial, of small rank, or degenerate, then so is $f r_T\colon T\to N'$.
\item Co-orient $r_T\times\id_\R\colon T\times\R\to N\times\R$ by the rule of \cite[Convention~5.4]{FMMS} with $\R$ in place of $I$: if $(\beta_T,\beta_N)$ is the co-orientation of $r_T$ at $w$, then $(\beta_T\wedge\beta_\R,\beta_N\wedge\beta_\R)$ is that of $r_T\times\id_\R$ at $(w,t)$. Then $\partial(T\times\R)=-(\partial T\times\R)$ as co-oriented maps to $N\times\R$, where $\partial T\times\R$ is co-oriented by the same rule. If $T$ is trivial, of small rank, or degenerate, then so is $T\times\R$.
\end{enumerate}
In particular, if $T\in Q^*(N)$ and $f r_T$ (resp.\ $r_T\times\id_\R$) is proper, then $f r_T\in Q^*(N')$ (resp.\ $T\times\R\in Q^*(N\times\R)$).
\end{lemma}

\begin{proof}
(a) This is the proof of \cite[Lemma~5.1]{FMMS}, which does not use properness. If $\rho$ reverses the co-orientation of $r_T$ and $r_T\rho=r_T$, then $fr_T\rho=fr_T$, and $\rho$ reverses the composite co-orientation because composition of co-orientations is associative. Since $D(fr_T)=Df\circ Dr_T$, small rank is preserved. Composition with $f$ commutes with taking boundaries: both $\partial(fr_T)$ and $f(\partial T)$ are $fr_Ti_{\partial T}$ with the composite of the boundary co-orientation of $i_{\partial T}$, that of $r_T$ and that of $f$ \cite[Section~5.1.1 and Definition~3.24]{FMMS}. So if $T$ is degenerate with $\partial T=T_1\sqcup T_2$, $T_1$ trivial and $T_2$ of small rank, then $\partial(fr_T)=f(T_1)\sqcup f(T_2)$ is again of this form, and $fr_T$ is degenerate.

(b) For the boundary, let $w\in\partial T$ (at a point of the top stratum of $\partial T$), let $\nu$ be an inward normal and $\beta_\partial$ the local orientation with $\beta_\partial\wedge\nu=\beta_T$. By \cite[Definition~3.24]{FMMS} the boundary inclusion is co-oriented by $(\beta_\partial,\beta_\partial\wedge\nu)$, so $\partial T$ is co-oriented by $(\beta_\partial,\beta_N)$. As manifolds $\partial(T\times\R)=\partial T\times\R$, with the same inward normal $\nu$, and $\beta_T\wedge\beta_\R=\beta_\partial\wedge\nu\wedge\beta_\R=(-\beta_\partial\wedge\beta_\R)\wedge\nu$; hence $\partial(T\times\R)$ is co-oriented by $(-\beta_\partial\wedge\beta_\R,\beta_N\wedge\beta_\R)$, the negative of the rule applied to $(\beta_\partial,\beta_N)$.

If $\rho$ is a co-orientation-reversing diffeomorphism of $T$ over $N$, then $\rho\times\id_\R$ is a diffeomorphism of $T\times\R$ over $N\times\R$; if $(\beta_T,\beta_N)$ represents the co-orientation near $\rho(w)$, then $(-\rho^*\beta_T,\beta_N)$ represents it near $w$, so the rule gives $(-\rho^*\beta_T\wedge\beta_\R,\beta_N\wedge\beta_\R)$ near $(w,t)$, which is the negative of the pullback by $\rho\times\id_\R$ of the co-orientation near $(\rho(w),t)$. Thus $\rho\times\id_\R$ reverses the co-orientation. If $v\ne0$ lies in $\ker D_wr_T$, then $(v,0)\in\ker D_{(w,t)}(r_T\times\id_\R)$, so small rank is preserved. If $T$ is degenerate with $\partial T=T_1\sqcup T_2$ as in (a), then $\partial(T\times\R)=-(T_1\times\R)\sqcup-(T_2\times\R)$ is the disjoint union of a trivial and a small rank manifold by what we have just shown, so $T\times\R$ is degenerate.

The final assertion follows by applying (a) or (b) to the trivial and the degenerate part of $T$ separately.
\end{proof}

For an open subset $U'\subset U$ and $W\in \PC^*(U)$ we write $W|_{U'}$ for the restriction of $r_W$ to $r_W^{-1}(U')$, with the restricted co-orientation; by \cite[Proposition~3.51]{FMMS} this is the pullback along the inclusion, and it represents the restriction map $\HG^*(U)\to\HG^*(U')$ (see the discussion preceding \cite[Theorem~5.40]{FMMS}).

\subsection{Cutting}
Let $\phi\colon N\to\R$ be smooth with $0$ a regular value of $\phi$ and of $\phi r_W$ (on every stratum). Then $W^0$, $W^-$, $W^+$ denote the fiber products of $W$ with $\phi^{-1}(0)$, $\phi^{-1}((-\infty,0])$, $\phi^{-1}([0,\infty))$; they are the subsets $(\phi r_W)^{-1}(0)$, etc., of $W$ \cite[Lemma~4.47]{FMMS}. With the co-orientations of \cite[Lemma~4.48]{FMMS} (the co-orientations of $W^\pm$ are the restrictions of that of $W$, and $\phi^{-1}(0)$ is normally co-oriented by the pullback of the positive normal of $0\in\R$), one has
\begin{equation}\label{eq:cut-boundary}
\partial(W^-)=-W^0\sqcup(\partial W)^-,\qquad \partial(W^+)=W^0\sqcup(\partial W)^+,\qquad (\partial W)^0=-\partial(W^0).
\end{equation}
By \cite[Corollary~4.55]{FMMS}, if $\phi$ takes values in $(-1,1)$, $T\in Q^*(N)$ and $r_T$ is transverse to $\phi^{-1}(0)$, then $T^\pm,T^0\in Q^*(N)$.

\subsection{Mayer--Vietoris}
Let $U,V\subset M$ be open. A \emph{separating function} \cite[Definition~5.27]{FMMS} is a smooth $\phi\colon U\cup V\to[-\tfrac12,\tfrac12]$ with $U-V\subset\phi^{-1}(-\tfrac12)$ and $V-U\subset\phi^{-1}(\tfrac12)$; it \emph{separates} $r_W\colon W\to U\cup V$ if $0$ is a regular value of $\phi$ and of $\phi r_W$. For $W\in\PC^q(U\cap V)$ separated by $\phi$, the subsets $W^+$ and $W^-$ define elements of $\PC^q(U)$ and $\PC^q(V)$ respectively, and $W^0$ defines an element of $\PC^{q+1}$ of each of $U\cap V$, $U$, $V$ and $U\cup V$ (discussion at the beginning of the proof of \cite[Theorem~5.40]{FMMS}, and \cite[Lemma~5.33]{FMMS}). The Mayer--Vietoris sequence \cite[Theorem~5.40]{FMMS} is the long exact sequence
\begin{equation}\label{eq:MV-Gamma}
\cdots\to \HG^q(U\cup V)\xrightarrow{\,i\,}\HG^q(U)\oplus\HG^q(V)\xrightarrow{\,j\,}\HG^q(U\cap V)\xrightarrow{\,\delta_\Gamma\,}\HG^{q+1}(U\cup V)\to\cdots
\end{equation}
with $i(\mathcal W)=(\mathcal W|_U,-\mathcal W|_V)$, $j(\mathcal W_1,\mathcal W_2)=\mathcal W_1|_{U\cap V}+\mathcal W_2|_{U\cap V}$, and $\delta_\Gamma[W]=[-W^0]$ for any separating function $\phi$ that separates a representing cocycle $W$ \cite[Definition~5.32]{FMMS}. That this is independent of the choices is \cite[Proposition~5.36]{FMMS}; see Appendix~\ref{app:536}.

\subsection{Cubulations}
Cubical complexes are as in \cite[Definition~6.2]{FMMS}. A smooth cubulation is a homeomorphism $h\colon|X|\to M$ whose restriction to each cube is a smooth map of manifolds with corners \cite[Section~6.2]{FMMS}; for a cube $\sigma$ of dimension $d$ we write $h_\sigma\colon I^d\to M$ for its characteristic map. The characteristic maps are topological embeddings, but we do \emph{not} need them to be smooth embeddings or immersions (see Remark~\ref{rem:embeddings}). The cubical chain complex $K_*(X)$ is free on the cubes, with the boundary of \cite[Section~6.3]{FMMS}, and $K^*(X)=\Hom(K_*(X),\Z)$ with $(dF^*)(\xi)=F^*(\partial\xi)$. The central subdivision $\sd X$ replaces each $I^d$ by $J^d$, the cubical complex of the $2^d$ subcubes of side $\tfrac12$ with vertex orders induced by $0<\tfrac12<1$ \cite[Sections~6.6.1--6.6.2]{FMMS}.

A precochain $r_W\colon W\to M$ is \emph{transverse to $X$} if it is transverse to every characteristic map of $X$ \cite[Definition~6.6]{FMMS}; these form a subcomplex $C^*_{\Gamma\tr X}(M)\subset\CG^*(M)$ whose inclusion is a quasi-isomorphism \cite[Theorem~6.7]{FMMS}. For $W\in\PC^q(N)$ and a compact oriented $r_E\colon E\to N$ of dimension $q$ transverse to it, $I_N(W,E)=a(W\times_NE)$ \cite[Definition~6.12]{FMMS}; by \cite[Lemma~6.13]{FMMS} it is the signed count of intersection points, a point counting $+1$ when the normal co-orientation of $W$ agrees with the orientation of $E$; and $I_N(W,E)=0$ if $W\in Q^q(N)$ \cite[Lemma~6.14]{FMMS}.

%======================================================================
\section{The combinatorial side: subdivision colimits}\label{sec:comb}
%======================================================================

\subsection{Iterated subdivisions}
Let $X_0=X$ and $X_{n+1}=\sd X_n$. Let $\sigma\in X$ have dimension $d$. A \emph{dyadic cube of level $n$} in $I^d$ is a product $Q=\prod_{i=1}^dQ_i$ in which each $Q_i$ is either an interval $[k2^{-n},(k+1)2^{-n}]$ or a point $\{k2^{-n}\}$; we write $a_Q\colon I^{\dim Q}\to Q$ for the increasing affine homeomorphism (coordinatewise order preserving). The cubes of $X_n$ whose minimal carrier in $X$ is $\sigma$ are exactly the images $h_\sigma(Q)$ of the dyadic cubes $Q$ of level $n$ with $Q\not\subset\partial I^d$ (dyadic cubes contained in $\partial I^d$ have smaller carriers), and the characteristic map of such a cube $G$ is
\[
h_G=h_\sigma\circ a_Q .
\]
This follows by induction on $n$ from the description of $J^d$ in \cite[Section~6.6.1]{FMMS}: the vertex orders on $J^d$ come from $0<\tfrac12<1$, so the identification of a subcube with a standard cube is the increasing affine map. In particular the canonical orientation of a subcube \cite[Section~6.3]{FMMS} is the image of that of $\sigma$ under an orientation-preserving affine map.

Write $\K=\bigsqcup_nX_n$ for the set of all cubes of all $X_n$, and for a cube $G$ write $|G|=h_G(I^{\dim G})\subset M$, a compact connected set. Since $M$ is locally compact and second countable, the CW complex $|X|$ is locally finite and $X$ is countable; hence each $X_n$ is locally finite and $\K$ is countable. For $U\subset M$ open put
\[
X_n(U)=\{G\in X_n:\ |G|\subset U\},\qquad \K_U=\bigsqcup_nX_n(U).
\]
Each $X_n(U)$ is a subcomplex of $X_n$. We fix a metric on $M$, for instance the one induced by a proper embedding into some $\R^L$.

\begin{lemma}\label{lem:mesh}
\begin{enumerate}[label=(\alph*)]
\item For $x\in M$ let $\mathrm{st}_n(x)$ be the union of the cubes of $X_n$ containing $x$. Then $\mathrm{st}_n(x)$ is a neighbourhood of $x$, and $\diam\,\mathrm{st}_n(x)\to0$ as $n\to\infty$.
\item The sets $|X_n(U)|$ increase with $n$, and every compact $K\subset U$ lies in $\interior|X_n(U)|$ for $n$ large.
\item If $G$ is a cube with $|G|\subset U\cup V$, there is $N$ such that every cube of the $N$-fold subdivision of $G$ lies in $U$ or in $V$.
\end{enumerate}
\end{lemma}

\begin{proof}
(a) A cube $h_\sigma(Q)$ of $X_n$ containing $x$ has a carrier $\sigma\ni x$, and only finitely many $\sigma$ contain $x$. Each $h_\sigma$ is uniformly continuous on $I^d$ and $\diam Q\le\sqrt d\,2^{-n}$, so the diameters tend to $0$. The union of the cubes of $X_n$ not containing $x$ is closed (local finiteness) and its complement is contained in $\mathrm{st}_n(x)$, since the cubes cover $M$.

(b) Each cube of $X_n(U)$ is the union of its subcubes, which lie in $X_{n+1}(U)$. For $x\in U$, (a) gives $\mathrm{st}_n(x)\subset U$ for large $n$, hence $x\in\interior|X_n(U)|$. The open sets $\interior|X_n(U)|$ increase and cover $U$; compactness concludes.

(c) Write $G=h_\sigma(Q_0)$. The relatively open sets $h_\sigma^{-1}(U)\cap Q_0$ and $h_\sigma^{-1}(V)\cap Q_0$ cover the compact set $Q_0$; dyadic subcubes of side less than $\lambda/\sqrt d$, $\lambda$ a Lebesgue number, lie in one of them.
\end{proof}

\subsection{The subdivision chain map}
On $K_*(I^1)$ define $\sd[0]=[0]$, $\sd[1]=[1]$, $\sd[0,1]=[0,\tfrac12]+[\tfrac12,1]\in K_*(J^1)$. This is a chain map, since $\partial\sd[0,1]=[\tfrac12]-[0]+[1]-[\tfrac12]=\sd\partial[0,1]$. Since $K_*(I^d)=K_*(I^1)^{\otimes d}$ and $K_*(J^d)=K_*(J^1)^{\otimes d}$ \cite[Section~6.3]{FMMS}, $\sd^{\otimes d}$ is a chain map (a tensor product of degree-$0$ chain maps, so no Koszul signs occur), and it commutes with the face inclusions $\delta_i^\varepsilon$ because $\sd[\varepsilon]=[\varepsilon]$. As $K_*(X)$ and $K_*(\sd X)$ are the colimits of these functors over the face category of $X$, we obtain a chain map
\[
\sd\colon K_*(X_n)\to K_*(X_{n+1}),\qquad G\mapsto\sum_{G'}G',
\]
the sum over the $2^{\dim G}$ subcubes $G'$ of $G$ of the same dimension; all coefficients are $+1$ because the subcubes carry the orientation of $G$. It maps $K_*(X_n(U))$ into $K_*(X_{n+1}(U))$.

The map $\sd$ is injective, with image a direct summand having a free complement: the sets of top-dimensional subcubes of distinct cubes are disjoint, and if for each $d$-cube $G$ we choose one subcube $c(G)$, then $\{\sd G\}\cup\{\text{all $d$-cubes of $X_{n+1}(U)$ other than the }c(G)\}$ is a basis of $K_d(X_{n+1}(U))$, obtained from the standard basis by a unitriangular change.

\subsection{The colimit complexes}
\begin{definition}
For $U\subset M$ open let
\begin{gather*}
\CK_*(U)=\colim\big(K_*(X_0(U))\xrightarrow{\sd}K_*(X_1(U))\xrightarrow{\sd}\cdots\big),\\
D^*(U)=\Hom(\CK_*(U),\Z)=\lim_nK^*(X_n(U)),
\end{gather*}
and $k^*(U)=H^*(D^*(U))$. For $U'\subset U$ the inclusions $X_n(U')\subset X_n(U)$ commute with $\sd$ and induce an injection $\CK_*(U')\hookrightarrow\CK_*(U)$ (filtered colimits are exact); dually we get the restriction $D^*(U)\to D^*(U')$, $\beta\mapsto\beta|_{U'}$, which restricts each level to the cubes lying in $U'$.
\end{definition}

\begin{lemma}\label{lem:free}
Each $\CK_d(U)$ is a free abelian group.
\end{lemma}
\begin{proof}
$\CK_d(U)=\bigcup_nA_n$ with $A_n\cong K_d(X_n(U))$ free and $A_{n+1}=A_n\oplus(\text{free})$ by the previous subsection; extending bases step by step gives a basis of the union.
\end{proof}

\begin{lemma}\label{lem:homology}
There is an isomorphism $H_*(\CK_*(U))\cong H_*(U;\Z)$, natural with respect to inclusions of open sets. Consequently $k^*(U)$ is abstractly isomorphic to $H^*(U;\Z)$.
\end{lemma}

\begin{proof}
Homology commutes with filtered colimits, so $H_*(\CK(U))=\colim_nH_*(K_*(X_n(U)))$. The set $|X_n(U)|$ is a subcomplex of the CW complex $M=|X_n|$, and $K_*(X_n(U))$ is its cellular chain complex: the identification of cubical chains with cellular chains in the proof of \cite[Theorem~6.4]{FMMS} sends a $k$-cube to the image of the fundamental class of $(I^k,\partial I^k)$ under its characteristic map, and uses nothing beyond the cubical complex structure. The identity of $M$ is a cellular map from the CW structure of $X_n$ to that of $X_{n+1}$, because each $k$-cube of $X_n$ is a union of cubes of $X_{n+1}$ of dimension $\le k$; on cellular chains it sends a $k$-cube $G$ to $\sum_{G'}\deg(G')\,G'$, where $G'$ runs over the $k$-subcubes, and $\deg(G')=+1$ since $h_{G'}=h_G\circ a$ with $a$ an orientation-preserving affine embedding and the fundamental class of $(I^k,\partial I^k)$ maps to the sum of those of the dyadic subcubes. Thus this cellular map is $\sd$. Since the isomorphism between cellular and singular homology is natural for cellular maps (see e.g.\ \cite[Chapter~4]{Mun84}), $H_*(\CK(U))\cong\colim_nH_*(|X_n(U)|)$. By Lemma~\ref{lem:mesh}(b) and compactness of supports of singular chains, this colimit is $H_*(U)$. The last assertion follows from Lemma~\ref{lem:free} and the universal coefficient theorem.
\end{proof}

\begin{lemma}[Strict Mayer--Vietoris]\label{lem:strictMV}
For $U,V\subset M$ open, the sequence
\[
0\to\CK(U\cap V)\xrightarrow{c\mapsto(c,c)}\CK(U)\oplus\CK(V)\xrightarrow{(x,y)\mapsto x-y}\CK(U\cup V)\to0
\]
is exact and split in each degree. Dually,
\begin{gather*}
0\to D(U\cup V)\xrightarrow{i_D}D(U)\oplus D(V)\xrightarrow{j_D}D(U\cap V)\to0,\\
i_D(\alpha)=(\alpha|_U,-\alpha|_V),\qquad j_D(\beta_1,\beta_2)=\beta_1|_{U\cap V}+\beta_2|_{U\cap V},
\end{gather*}
is a short exact sequence of cochain complexes.
\end{lemma}

\begin{proof}
\emph{Surjectivity.} Let $x\in\CK(U\cup V)$ be represented by $x_n\in K(X_n(U\cup V))$, a finite combination of cubes. By Lemma~\ref{lem:mesh}(c) there is $N$ with $\sd^Nx_n\in K(X_{n+N}(U))+K(X_{n+N}(V))$, and $x=[\sd^Nx_n]$.

\emph{Exactness in the middle.} It suffices to show $\CK(U)\cap\CK(V)=\CK(U\cap V)$ inside $\CK(U\cup V)$. Represent $x\in\CK(U)\cap\CK(V)$ by elements of $K(X_N(U))$ and of $K(X_N(V))$ at a common level $N$; since $K(X_N(U\cup V))\to\CK(U\cup V)$ is injective, these two elements coincide, so their support consists of cubes lying in $U$ and in $V$, hence in $U\cap V$.

The first map is clearly injective. As $\CK(U\cup V)$ is free (Lemma~\ref{lem:free}), the sequence splits in each degree, and $\Hom(-,\Z)$ preserves exactness; the dual maps are $i_D$ and $j_D$.
\end{proof}

We write $\delta_D\colon k^q(U\cap V)\to k^{q+1}(U\cup V)$ for the connecting homomorphism: if $w$ is a cocycle, $j_D(\beta_1,\beta_2)=w$ and $(d\beta_1,d\beta_2)=i_D(\alpha)$, then $\delta_D[w]=[\alpha]$.

\begin{lemma}\label{lem:comb-disjoint}
If $U=\bigsqcup_\alpha U_\alpha$ with the $U_\alpha$ open, the restrictions give an isomorphism $D^*(U)\cong\prod_\alpha D^*(U_\alpha)$, hence $k^*(U)\cong\prod_\alpha k^*(U_\alpha)$.
\end{lemma}
\begin{proof}
A cube is connected, so a cube contained in $U$ lies in exactly one $U_\alpha$. Hence
\[K_*(X_n(U))=\textstyle\bigoplus_\alpha K_*(X_n(U_\alpha))\]
compatibly with $\sd$; colimits commute with direct sums, $\Hom(-,\Z)$ turns direct sums into products, and cohomology commutes with products.
\end{proof}

\begin{lemma}\label{lem:level0}
The inclusion $K_*(X)\to\CK_*(M)$ is a chain homotopy equivalence; hence the projection $\pi_0\colon D^*(M)\to K^*(X)$ to level $0$ is a quasi-isomorphism.
\end{lemma}
\begin{proof}
By the proof of Lemma~\ref{lem:homology}, each $\sd$ induces the identity of $H_*(M)$ under the cellular identifications, so the map to the colimit is a homology isomorphism. Both complexes are free (Lemma~\ref{lem:free}) and vanish in negative degrees, so it is a chain homotopy equivalence by \cite[Theorem~46.2]{Mun84} (used in the same way in the proof of \cite[Theorem~6.4]{FMMS}); applying $\Hom(-,\Z)$ preserves chain homotopy equivalences, and the dual of the inclusion is $\pi_0$.
\end{proof}

%======================================================================
\section{Transversality to all subdivided cubes}\label{sec:transverse}
%======================================================================

\begin{definition}
Let $U\subset M$ be open. A map $r_W\colon W\to U$ from a manifold with corners is \emph{$\K_U$-transverse} if it is transverse to $h_G\colon I^{\dim G}\to U$ for every $G\in\K_U$. We write $C^*_{\Gamma\tr\K_U}(U)\subset\CG^*(U)$ for the set of cochains represented by $\K_U$-transverse precochains.
\end{definition}

The discussion following \cite[Definition~6.6]{FMMS} applies verbatim to any family of maps in place of the characteristic maps of $X$: the $\K_U$-transverse precochains are closed under $\sqcup$, $-$ and $\partial$ (boundary pieces of transverse maps are transverse, Section~\ref{sec:conv}), and a $\K_U$-transverse precochain represents $0$ in the transverse complex if and only if it lies in $Q^*(U)$. Hence $C^*_{\Gamma\tr\K_U}(U)$ is a subcomplex of $\CG^*(U)$, and two $\K_U$-transverse representatives of the same cochain differ by a $\K_U$-transverse element of $Q^*(U)$.

\subsection{Locality}

\begin{lemma}\label{lem:locality}
Let $r_W\colon W\to U$ be $\K_U$-transverse. Then for every cube $G\in\K$ (not necessarily lying in $U$), $r_W$ is transverse to the restriction of $h_G$ to the open subset $h_G^{-1}(U)\subset I^{\dim G}$. In particular, if $U\subset U'$, then $W\to U\hookrightarrow U'$ is $\K_{U'}$-transverse.
\end{lemma}

\begin{proof}
Let $x\in S^j(W)$ and let $y\in I^{\dim G}$ lie in the open face $\sigma'$, with $r_W(x)=h_G(y)=z\in U$. For each $N$ the $N$-fold subdivision of $G$ decomposes $\sigma'$ into open cells; let $\mathring Q$ be the one containing $y$, where $Q$ is a dyadic cube of level $N$ in $I^{\dim G}$; it corresponds to a cube $G_N\in\K$ with $h_{G_N}=h_G\circ a_Q$, and $y\in\mathring Q\subset\sigma'$. By Lemma~\ref{lem:mesh}(a), $|G_N|\subset U$ for $N$ large, so $G_N\in\K_U$. The point $a_Q^{-1}(y)$ lies in the top stratum of $I^{\dim Q}$, so by hypothesis $Dr_W(T_xS^jW)+Dh_{G_N}(T\,I^{\dim Q})=T_zM$. Since $\mathring Q\subset\sigma'$,
\[
Dh_{G_N}(T\,I^{\dim Q})=Dh_G(T_y\mathring Q)\subset Dh_G(T_y\sigma'),
\]
so $Dr_W(T_xS^jW)+Dh_G(T_y\sigma')=T_zM$. The last assertion follows because the cubes of $\K_{U'}$ meet the image of $W$ only in $U$.
\end{proof}

\subsection{A parametric moving lemma}

The following is the parametric transversality theorem \cite[Theorem~2.16]{FMMS}, \cite[Section~2.3]{GP74}, stated there for transversality to a submanifold $Z$ and here for transversality to a smooth map $g$, which need not be an embedding; we include the short proof.

\begin{lemma}\label{lem:param}
Let $P$, $S$, $Z$ be manifolds without boundary, $\Phi\colon P\times S\to N$ a submersion and $g\colon Z\to N$ smooth. Then for almost every $s\in S$ the map $\Phi_s=\Phi(-,s)$ is transverse to $g$.
\end{lemma}

\begin{proof}
Since $\Phi$ is a submersion, $(\Phi,g)\colon P\times S\times Z\to N\times N$ is transverse to the diagonal, so $\mathcal P=\{(x,s,z):\Phi(x,s)=g(z)\}$ is a submanifold with $T\mathcal P=\{(a,b,c):D\Phi(a,b)=Dg(c)\}$. By Sard's theorem (see e.g.\ \cite{GP74}) almost every $s$ is a regular value of the projection $\mathcal P\to S$. Let $s$ be one, $(x,s,z)\in\mathcal P$ and $v\in T_{g(z)}N$. Write $v=D\Phi(a',b')$. By regularity there is $(a,b',c)\in T\mathcal P$, i.e.\ $D\Phi(a,b')=Dg(c)$. Then $v=D\Phi_s(a'-a)+Dg(c)$.
\end{proof}

The next lemma isolates the properness estimate from the proof of \cite[Proposition~6.8]{FMMS}; we give the short proof, and stress that the estimate is uniform in the parameter $s_0$.

\begin{lemma}\label{lem:proper}
Let $N$ be a manifold without boundary, properly embedded in $\R^L$ and given the induced metric $|\cdot|$. Let $\epsilon\colon N\to(0,\infty)$ be smooth and such that the $\epsilon$-neighbourhood $N_\epsilon=\{z\in\R^L:|z-y|<\epsilon(y)\text{ for some }y\in N\}$ carries the closest-point retraction $\pi\colon N_\epsilon\to N$, a submersion \cite[Theorem~2.17 and Remark~2.18]{FMMS}. Let $D^L$ be the open unit ball. Then there is a smooth $\eta\colon N\to(0,\infty)$ with $\eta<\epsilon$ such that for \emph{every} $s_0\in D^L$ the map
\[
H_{s_0}\colon N\times I\to N,\qquad H_{s_0}(y,t)=\pi\big(y+t\,\eta(y)\,s_0\big),
\]
is a well-defined smooth homotopy with $H_{s_0}(-,0)=\id_N$, and both $H_{s_0}$ and $H_{s_0}(-,1)$ are proper.
\end{lemma}

\begin{proof}
The projection $p\colon N\times I\to N$ is proper, so by \cite[Lemma~2.23]{FMMS} there is a continuous $\varepsilon'\colon N\times I\to(0,\infty)$ such that every continuous $G\colon N\times I\to N$ with $|G(y,t)-y|<\varepsilon'(y,t)$ for all $(y,t)$ is proper. The function $\varepsilon''(y)=\min\{\epsilon(y),\ \tfrac12\min_{t\in I}\varepsilon'(y,t)\}$ is continuous and positive, as $I$ is compact. Choose a locally finite open cover $\{U_j\}$ of $N$ with each $\bar U_j$ compact, and $0<b_j<\min_{\bar U_j}\varepsilon''$; \cite[Lemma~6.9]{FMMS} gives a smooth $\eta$ with $0<\eta(y)<b_j$ for $y\in\bar U_j$, hence $0<\eta<\varepsilon''$ on $N$.

Fix $s_0\in D^L$ and $(y,t)\in N\times I$, and put $z=y+t\eta(y)s_0$. Then $|z-y|\le\eta(y)|s_0|<\eta(y)<\epsilon(y)$, so $z\in N_\epsilon$ and $H_{s_0}$ is defined and smooth. Since $\pi(z)$ is a point of $N$ closest to $z$ and $y\in N$, $|z-\pi(z)|\le|z-y|<\eta(y)$. Hence
\begin{equation}\label{eq:proper-estimate}
|y-H_{s_0}(y,t)|\le|y-z|+|z-\pi(z)|<2\eta(y)<\varepsilon'(y,t).
\end{equation}
The function $\eta$ was chosen independently of $s_0$, and \eqref{eq:proper-estimate} only uses $|s_0|<1$ and $0\le t\le1$; so the estimate is uniform in $s_0\in D^L$, and $H_{s_0}$ is proper for every $s_0\in D^L$. Moreover $H_{s_0}(y,0)=\pi(y)=y$, and $H_{s_0}(-,1)$ is the restriction of the proper map $H_{s_0}$ to the closed subset $N\times\{1\}$, hence proper.
\end{proof}

\begin{proposition}\label{prop:moving}
Let $N$ be a manifold without boundary and $\{g_j\colon E_j\to N\}_{j\in J}$ a countable family of smooth maps from manifolds with corners; the family need not be locally finite. Let $r_V\colon V\to N$ and $r_W\colon W\to N$ be proper smooth maps from manifolds with corners such that $r_W$ is transverse to every $g_j$ ($V$ or $W$ may be empty). Then there is a proper smooth homotopy $H\colon N\times I\to N$ with $H(-,0)=\id_N$ and $H(-,1)$ proper such that for all $j$:
\begin{enumerate}[label=(\roman*)]
\item $H(-,1)\circ r_V$ is transverse to $g_j$;
\item $H\circ(r_W\times\id_I)\colon W\times I\to N$ is transverse to $g_j$.
\end{enumerate}
\end{proposition}

\begin{proof}
As in the proof of \cite[Proposition~6.8]{FMMS}, choose a proper embedding $N\subset\R^L$ and an $\epsilon$-neighbourhood $N_\epsilon$ with its closest-point submersion $\pi\colon N_\epsilon\to N$ \cite[Theorem~2.17]{FMMS} (cf.\ \cite[Section~2.3]{GP74}), and let $\eta\colon N\to(0,\infty)$ be as in Lemma~\ref{lem:proper}. Let $D^L$ be the open unit ball and
\[
F(y,s)=\pi(y+\eta(y)s),\qquad (y,s)\in N\times D^L .
\]
For fixed $y$, $s\mapsto F(y,s)$ is a submersion, being the composite of a diffeomorphism of $D^L$ onto the open ball $B(y,\eta(y))\subset N_\epsilon$ with $\pi$. By Lemma~\ref{lem:proper}, $H_{s_0}(y,t)=F(y,ts_0)$ is a proper smooth homotopy with $H_{s_0}(-,0)=\id_N$ and $H_{s_0}(-,1)$ proper, for \emph{every} $s_0\in D^L$; so properness imposes no condition on $s_0$, and $s_0$ may be chosen for transversality alone. We choose $s_0$ satisfying the following conditions; each holds for almost every $s_0$, and only countably many pairs consisting of a stratum of $V$ or $W$ and a stratum of some $E_j$ occur, so the conditions hold simultaneously on a set of full measure.

(A) For each stratum $S^k(V)$, the map $S^k(V)\times D^L\to N$, $(v,s)\mapsto F(r_Vv,s)$, is a submersion. By Lemma~\ref{lem:param}, for almost every $s_0$ the map $F(-,s_0)\circ r_V|_{S^k(V)}$ is transverse to $g_j|_{S^\ell(E_j)}$ for all $\ell,j$. This gives (i).

(B) The same applied to $W$: for almost every $s_0$, $F(-,s_0)\circ r_W$ is transverse to every $g_j$.

(C) On $S^k(W)\times(0,1)\times D^L$ consider $\Psi(w,t,s)=F(r_Ww,ts)$. Its derivative in $s$ is $t\cdot D_2F(r_Ww,ts)$, which is surjective since $t>0$ and $|ts|<1$. So $\Psi$ is a submersion and Lemma~\ref{lem:param} shows that for almost every $s_0$ the map $(w,t)\mapsto F(r_Ww,ts_0)$ on $S^k(W)\times(0,1)$ is transverse to every $g_j|_{S^\ell(E_j)}$.

The strata of $W\times I$ are $S^k(W)\times(0,1)$, $S^k(W)\times\{0\}$ and $S^k(W)\times\{1\}$. On them $H\circ(r_W\times\id_I)$, with $H=H_{s_0}$, restricts respectively to the map of (C), to $r_W$ (transverse by hypothesis; the tangent space of the stratum is $T S^k(W)$), and to the map of (B). This proves (ii).
\end{proof}

\begin{remark}\label{rem:stability}
The first half of the proof of \cite[Proposition~6.8]{FMMS} (almost every $s$ moves $V$ into transverse position) works for any countable family. The second half, which keeps the already transverse $W$ transverse along the homotopy, is a stability argument: it uses that the image of $W\times\bar D^N_{1/2}$ (or of $K\times\bar D^N_{1/2}$ with $K$ compact) meets only finitely many faces of the cubulation. This holds for the locally finite family of cubes of $X$ but fails for $\K_U$: every nonempty open set meets cubes of every level. Part (C) above avoids stability altogether: for $t>0$ the homotopy is a submersion in the parameter, and at $t=0$ it is $r_W$ itself. Applied to the family of cubes of $X$, the argument also gives a short alternative to the non-compact case of \cite[Proposition~6.8]{FMMS}.
\end{remark}

\begin{theorem}\label{thm:transverse-qi}
For every open $U\subset M$, the inclusion $C^*_{\Gamma\tr\K_U}(U)\hookrightarrow\CG^*(U)$ is a quasi-isomorphism. The same holds for transversality to any countable family of smooth maps into $U$ from manifolds with corners, e.g.\ to the cubes of $X$.
\end{theorem}

\begin{proof}
We follow the structure of the proof of \cite[Theorem~6.7]{FMMS}, with $M$ replaced by $U$, the cubulation replaced by the family $\mathcal G=\{h_G\}_{G\in\K_U}$ (or by any countable family), and \cite[Proposition~6.8]{FMMS} replaced by Proposition~\ref{prop:moving}; ``transverse'' means transverse to every member of $\mathcal G$. The argument uses exactly the following two properties of Proposition~\ref{prop:moving}, for proper maps $r_V$, $r_W$ from manifolds with corners into $U$ with $r_W$ transverse:
\begin{enumerate}[label=(P\arabic*)]
\item there is a proper smooth homotopy $H\colon U\times I\to U$ with $H(-,0)=\id_U$ and $H(-,1)$ proper, such that $H(-,1)\circ r_V$ is transverse;
\item the homotopy $H$ in (P1) can be chosen so that in addition $H\circ(r_W\times\id_I)$ is transverse.
\end{enumerate}
In both cases we co-orient $H$ by the co-orientation induced by the tautological co-orientation of $H(-,0)=\id_U$ \cite[Definition~3.31]{FMMS}, and $H(-,1)$ by the induced co-orientation; then $H$ is a proper co-oriented homotopy from $\id_U$ to $H(-,1)$ in the sense of \cite[Definition~3.29]{FMMS}.

\emph{Surjectivity on cohomology.} Let $V\in\PC^*(U)$ be a cocycle. Apply (P1) to $r_V$ and put $V'=H(-,1)\circ r_V$ with the composite co-orientation. It is proper, being a composite of proper maps, and it is transverse, so it is a cocycle of $C^*_{\Gamma\tr\mathcal G}(U)$ (its boundary $\partial V'=H(-,1)(\partial V)$ lies in $Q^*(U)$ by \cite[Lemma~5.1]{FMMS} and is transverse). By \cite[Corollary~5.9]{FMMS}, applied to the proper co-oriented homotopy $H$ from $f=\id_U$ to $g=H(-,1)$, the cocycles $f(V)=V$ and $g(V)=V'$ are cohomologous in $\CG^*(U)$ (this is \cite[Proposition~5.15]{FMMS}). Hence $[V]$ lies in the image of $H^*(C_{\Gamma\tr\mathcal G}(U))$.

\emph{Injectivity on cohomology.} Let $W$ be a transverse precochain with $\partial W\in Q^*(U)$ whose class in $\HG^*(U)$ vanishes, i.e.\ there is $V\in\PC^*(U)$ with $\partial V\sqcup -W\in Q^*(U)$. Apply (P1) and (P2) to $r_V$ and $r_W$, and put
\[
V'=H(-,1)\circ r_V,\quad W'=H(-,1)\circ r_W,\quad Y=H\circ(r_W\times\id_I),\quad B=H\circ(r_{\partial W}\times\id_I)|_{\partial W\times I},
\]
with $V',W'$ co-oriented by composition, $r_W\times\id_I$ co-oriented by \cite[Convention~5.4]{FMMS}, and $B$ co-oriented as a part of $\partial Y$. All of these are proper: $V'$ and $W'$ as composites of proper maps, $Y$ and $H\circ(r_{\partial W}\times\id_I)$ by \cite[Lemma~5.7]{FMMS}. By \cite[Corollary~5.6]{FMMS}, $Y$ is a co-oriented homotopy from $W=\id_U(W)$ to $W'$, so by \cite[Definition~3.29]{FMMS}
\[
\partial Y=W'\sqcup -W\sqcup B .
\]
Put $Z=V'\sqcup-Y\in\PC^*(U)$. It is transverse by (P1) and (P2), and so is $\partial Z$ (boundary pieces of transverse maps are transverse, Section~\ref{sec:conv}). Now
\[
\partial Z\sqcup -W=\partial V'\sqcup-\partial Y\sqcup-W=(\partial V'\sqcup -W')\sqcup(W\sqcup -W)\sqcup -B .
\]
Here $\partial V'\sqcup-W'=H(-,1)(\partial V\sqcup-W)$, because composition with $H(-,1)$ commutes with boundaries \cite[Section~5.1.1]{FMMS}; it lies in $Q^*(U)$ by \cite[Lemma~5.1]{FMMS}. The precochain $W\sqcup-W$ is trivial (interchange the two copies). Finally $\partial W\in Q^*(U)$, so $H\circ(r_{\partial W}\times\id_I)\in Q^*(U)$ by \cite[Lemma~5.7]{FMMS}, and $B$ is this precochain up to the sign of its co-orientation on each component; since triviality, small rank and degeneracy do not depend on the co-orientation, $B\in Q^*(U)$. Hence $\partial Z\sqcup-W\in Q^*(U)$. As it is also transverse, it represents $0$ in $C^*_{\Gamma\tr\mathcal G}(U)$ (see the discussion before Lemma~\ref{lem:locality}), i.e.\ $W=\partial Z$ there, and $W$ represents $0$ in $H^*(C_{\Gamma\tr\mathcal G}(U))$.
\end{proof}

%======================================================================
\section{The intersection maps}\label{sec:I}
%======================================================================

\begin{definition}
Let $W\in\PC^q(U)$ be $\K_U$-transverse. For $G\in X_n(U)$ with $\dim G=q$, regard $h_G\colon I^q\to U$ as a compact oriented prechain and set
\[
I_U(W)_n(G)=a(W\times_UG)=I_U(W,h_G)\in\Z .
\]
This defines $I_U(W)_n\in K^q(X_n(U))$.
\end{definition}

\begin{lemma}\label{lem:I-props}
Let $W$ be a $\K_U$-transverse precochain on $U$.
\begin{enumerate}[label=(\alph*)]
\item If $W\in Q^*(U)$, then $I_U(W)_n=0$ for all $n$.
\item $I_U(\partial W)_n=d\,I_U(W)_n$.
\item $\sd^*I_U(W)_{n+1}=I_U(W)_n$.
\item For $U'\subset U$ open, $I_{U'}(W|_{U'})_n=I_U(W)_n|_{X_n(U')}$.
\end{enumerate}
Consequently $I_U(W)=(I_U(W)_n)_n\in\lim_nK^*(X_n(U))=D^*(U)$, and $I_U\colon C^*_{\Gamma\tr\K_U}(U)\to D^*(U)$ is a well-defined chain map commuting with restrictions.
\end{lemma}

\begin{proof}
(a) For $G\in X_n(U)$, $h_G\in PC^\Gamma_q(U)$ is transverse to $W$, so $I_U(W,h_G)=0$ by \cite[Lemma~6.14]{FMMS}.

(b) This is the computation in the proof of \cite[Proposition~6.16]{FMMS}, which applies to each cube $G\in X_n(U)$ and its faces (all of which lie in $X_n(U)$, so $W$ is transverse to them): by \cite[Proposition~3.77]{FMMS}, when $\dim(W\times_UG)=1$ one has $\partial(W\times_UG)=-(\partial W)\times_UG\sqcup W\times_U\partial G$, and the augmentation of the boundary of a compact $1$-manifold with corners vanishes; the cubical boundary of $G$ agrees with its geometric boundary \cite[Section~6.4]{FMMS}.

(c) Let $G\in X_n(U)$ have dimension $q$ and let $(x,y)\in W\times_UG$ with $x\in S^j(W)$. Suppose $y$ lies in an open cell of dimension $p<q$ of the subdivision of $G$; this cell is the interior of a cube $G''\in X_{n+1}(U)$, and transversality of $W$ to $h_{G''}$ at the corresponding interior point requires $(m-q-j)+p\ge m$, which is impossible. Hence every intersection point lies in the open top cell of exactly one $q$-subcube $G'$ of $G$, and $x\in S^0(W)$. This gives a bijection of point sets $W\times_UG=\bigsqcup_{G'}W\times_UG'$. By \cite[Lemma~6.13]{FMMS} the sign of a point is determined by comparing the normal co-orientation of $W$ with the orientation of $G$, equivalently of $G'$ (Section~\ref{sec:comb}). Hence $\sum_{G'}a(W\times_UG')=a(W\times_UG)$, i.e.\ $(\sd^*I_U(W)_{n+1})(G)=I_U(W)_n(G)$.

(d) For $|G|\subset U'$, $W|_{U'}\times_{U'}G=W\times_UG$ with the same signs, since the co-orientation of $W|_{U'}$ is the restricted one.

By (a), $I_U$ does not depend on the $\K_U$-transverse representative; by (b) it is a chain map; by (c) the levels are compatible; and (d) is naturality.
\end{proof}

\begin{remark}\label{rem:sign-check}
As a sanity check of the sign conventions in (b), take $M=\R^2$, $G=[0,1]^2$ with orientation $e_1\wedge e_2$, and $W=\{(\tfrac12,y):y\ge\tfrac12\}$ with co-orientation $(e_2,e_1\wedge e_2)$, so that its normal co-orientation is $-e_1$. By \cite[Definition~3.24]{FMMS} (inward normal $+e_2$) the point $\partial W$ has co-orientation $(1,e_1\wedge e_2)$, so $I(\partial W)(G)=+1$. On the other side, the edge $\{x_2=1\}$ appears in $\partial G$ with coefficient $-1$ and meets $W$ with sign $-1$, so $I(W)(\partial G)=+1$.
\end{remark}

By Theorem~\ref{thm:transverse-qi}, the inclusion $\iota_U\colon H^*(C_{\Gamma\tr\K_U}(U))\to\HG^*(U)$ is an isomorphism.

\begin{definition}
For $U\subset M$ open let $\tau_U=I_U\circ\iota_U^{-1}\colon\HG^*(U)\to k^*(U)$.
\end{definition}

Since restriction of geometric cochains along an open inclusion is $W\mapsto W|_{U'}$ and preserves $\K$-transversality, Lemma~\ref{lem:I-props}(d) shows that $\tau$ is a natural transformation $\HG^*(-)\Rightarrow k^*(-)$ of functors on the poset of open subsets of $M$.

%======================================================================
\section{Cutting and the Mayer--Vietoris ladder}\label{sec:MV}
%======================================================================

\begin{lemma}\label{lem:cut-transverse}
Let $N$ be a manifold without boundary, $r_W\colon W\to N$ and $g\colon E\to N$ transverse, and $\phi\colon N\to\R$ smooth with $0$ a regular value of $\phi$ and of $\phi r_W$. Suppose that $0$ is also a regular value of $\phi\circ\rho$ on every stratum of $W\times_NE$, where $\rho\colon W\times_NE\to N$ is the canonical map. Then $W^0\to N$ is transverse to $g$.
\end{lemma}

\begin{proof}
By \cite[Theorem~2.28]{FMMS} the strata of $W\times_NE$ are the $S^k(W)\times_NS^\ell(E)$, and as in the proof of \cite[Lemma~5.38]{FMMS} the strata of $W^0$ are the $S^k(W)^0=S^k(W)\cap(\phi r_W)^{-1}(0)$. Let $x\in S^k(W)^0$, $y\in S^\ell(E)$ with $r_W(x)=g(y)=z$. Put $A=T_xS^k(W)$, $A^0=\ker(d\phi\circ Dr_W|_A)=T_xS^k(W)^0$ and $B=Dg(T_yS^\ell(E))$. Given $v\in T_zN$, transversality gives $v=Dr_Wa+b$ with $a\in A$, $b\in B$. Since $T_{(x,y)}(S^k(W)\times_NS^\ell(E))=\{(a_1,c_1):Dr_Wa_1=Dg\,c_1\}$ and $0$ is a regular value of $\phi\rho$ there, there is $(a_1,c_1)$ with $Dr_Wa_1=Dg\,c_1$ and $d\phi(Dr_Wa_1)=d\phi(Dr_Wa)$. Then $a-a_1\in A^0$ and $v=Dr_W(a-a_1)+(b+Dg\,c_1)$ with $b+Dg\,c_1\in B$.
\end{proof}

\begin{lemma}\label{lem:choose-phi}
Let $U,V\subset M$ be open and $W\in\PC^q(U\cap V)$ be $\K_{U\cap V}$-transverse. There is a separating function $\phi$ for $U$ and $V$ such that $0$ is a regular value of $\phi$, of $\phi r_W$, and, for every $G\in\K$, of $\phi\circ\rho_G$, where $\rho_G\colon W\times_{U\cap V}E_G\to U\cap V$ and $E_G=h_G^{-1}(U\cap V)$. For any such $\phi$:
\begin{enumerate}[label=(\alph*)]
\item $W^+\in\PC^q(U)$ is $\K_U$-transverse and $W^-\in\PC^q(V)$ is $\K_V$-transverse;
\item $W^0$, as an element of $\PC^{q+1}$ of $U\cup V$, $U$ or $V$, is $\K_{U\cup V}$-, $\K_U$-, resp.\ $\K_V$-transverse;
\item for every $G\in X_n(U\cap V)$ with $\dim G=q$, $a(W\times_{U\cap V} G)=a(W^+\times_{U\cap V} G)+a(W^-\times_{U\cap V} G)$.
\end{enumerate}
\end{lemma}

\begin{proof}
By Lemma~\ref{lem:locality}, $r_W$ is transverse to $h_G|_{E_G}$ for every $G\in\K$, so each $W\times_{U\cap V}E_G$ is a manifold with corners \cite[Theorem~2.28]{FMMS}. Applying \cite[Lemma~5.28]{FMMS} to the countable collection consisting of $r_W$ and the maps $\rho_G$ ($G\in\K$), all regarded as maps to $U\cup V$, gives $\phi$.

The precochain properties of $W^\pm$ and $W^0$ (properness into the indicated open sets) are those recalled in Section~\ref{sec:conv}. For transversality, note that all these maps take values in $U\cap V$, so only the restrictions $h_G|_{E_G}$ matter. By \cite[Theorem~2.28]{FMMS} applied to $W^\pm\cong[0,\infty)\times_\R W$, resp.\ $(-\infty,0]\times_\R W$ \cite[Lemma~4.47]{FMMS}, the strata of $W^\pm$ are the open subsets $S^k(W)\cap\{\pm\phi r_W>0\}$ of strata of $W$ together with the strata $S^k(W)^0$ of $W^0$. The former are transverse to every $h_G|_{E_G}$ by Lemma~\ref{lem:locality}; the latter by Lemma~\ref{lem:cut-transverse} with $N=U\cap V$, $E=E_G$, $g=h_G|_{E_G}$. This proves (a) and (b).

For (c), $W^+\cap W^-=W^0$ and $\dim W^0+\dim G=m-1<m$, so transversality forces $W^0\times_{U\cap V} G=\emptyset$; hence $W\times_{U\cap V} G=(W^+\times_{U\cap V} G)\sqcup(W^-\times_{U\cap V} G)$, and the signs agree because the co-orientations of $W^\pm$ are restrictions of that of $W$ \cite[Lemma~4.48]{FMMS}.
\end{proof}

\begin{proposition}\label{prop:ladder}
For open $U,V\subset M$, the maps $\tau$ fit into a diagram from the sequence \eqref{eq:MV-Gamma} to the long exact sequence of Lemma~\ref{lem:strictMV}, in which
\[
\tau\circ i=i_D\circ\tau,\qquad \tau\circ j=j_D\circ\tau,\qquad \tau_{U\cup V}\circ\delta_\Gamma=-\,\delta_D\circ\tau_{U\cap V}.
\]
\end{proposition}

\begin{proof}
The first two identities follow from the naturality of $\tau$ with respect to restrictions; the signs in $i,j$ and in $i_D,j_D$ are the same.

For the third, let $\mathcal W\in\HG^q(U\cap V)$. By Theorem~\ref{thm:transverse-qi} choose a $\K_{U\cap V}$-transverse cocycle $W$ representing it, choose $\phi$ as in Lemma~\ref{lem:choose-phi}, and put $w=I_{U\cap V}(W)$, so $\tau_{U\cap V}\mathcal W=[w]$.

\emph{Lift.} Let $\beta_1=I_U(W^+)\in D^q(U)$ and $\beta_2=I_V(W^-)\in D^q(V)$. Since $W^\pm$ already map to $U\cap V$, $W^\pm|_{U\cap V}=W^\pm$, and Lemma~\ref{lem:I-props}(d) and Lemma~\ref{lem:choose-phi}(c) give $j_D(\beta_1,\beta_2)=I_{U\cap V}(W^+)+I_{U\cap V}(W^-)=w$.

\emph{Coboundary.} By \eqref{eq:cut-boundary}, $\partial W^+=W^0\sqcup(\partial W)^+$ in $\PC^*(U)$ and $\partial W^-=-W^0\sqcup(\partial W)^-$ in $\PC^*(V)$. As $W$ is a cocycle, $\partial W\in Q^*(U\cap V)$, so $(\partial W)^\pm\in Q^*(U\cap V)$ by \cite[Corollary~4.55]{FMMS}, hence $(\partial W)^+\in Q^*(U)$ and $(\partial W)^-\in Q^*(V)$. They are transverse, being boundary pieces of the transverse $W^\pm$. By Lemma~\ref{lem:I-props}(a),(b),
\[
d\beta_1=I_U(W^0),\qquad d\beta_2=-I_V(W^0).
\]
Let $\alpha=I_{U\cup V}(W^0)\in D^{q+1}(U\cup V)$. By Lemma~\ref{lem:I-props}(d), $i_D(\alpha)=(I_U(W^0),-I_V(W^0))=(d\beta_1,d\beta_2)$, so $\delta_D[w]=[\alpha]$. On the other hand $\delta_\Gamma\mathcal W$ is represented by $-W^0$, computed with our $\phi$ (legitimately, by \cite[Proposition~5.36]{FMMS} or Corollary~\ref{cor:536}), and $W^0$ is $\K_{U\cup V}$-transverse, so $\tau_{U\cup V}\delta_\Gamma\mathcal W=[I_{U\cup V}(-W^0)]=-[\alpha]=-\delta_D\tau_{U\cap V}\mathcal W$.
\end{proof}

Replacing $\delta_D$ by $-\delta_D$ in the lower row keeps it exact and makes the ladder commute strictly.

\begin{remark}
In \cite[Section~5.2.3]{FMMS} the authors warn that the cutting function must factor through the target, since otherwise $W^\pm$ need not be trivial when $W$ is. In the argument above $\phi$ is a function on $U\cup V$, so \cite[Corollary~4.55]{FMMS} applies.
\end{remark}

%======================================================================
\section{Euclidean open sets and disjoint unions}\label{sec:base}
%======================================================================

\begin{lemma}\label{lem:euclid}
If $U\subset M$ is open and diffeomorphic to $\R^m$, or $U=\emptyset$, then $\tau_U$ is an isomorphism.
\end{lemma}

\begin{proof}
For $U=\emptyset$ both sides vanish. Otherwise, by \cite[Example~5.21]{FMMS}, $\HG^q(U)=0$ for $q\ne0$ and $\HG^0(U)\cong\Z$, generated by $\id_U$ with its tautological co-orientation. Since $\id_U$ is a submersion, it is $\K_U$-transverse. For a vertex $v\in\K_U$ (positively oriented), \cite[Proposition~3.80]{FMMS} gives $U\times_Uv=v$, so $I_U(\id_U)(v)=1$, as in \cite[Example~6.17]{FMMS}. Thus $\tau_U[\id_U]=[\varepsilon]$, where $\varepsilon$ takes the value $1$ on every vertex at every level; these are compatible because $\sd[v]=[v]$.

By Lemma~\ref{lem:homology}, $H_*(\CK(U))\cong H_*(\mathrm{pt})$, so by the universal coefficient theorem $k^q(U)=0$ for $q\ne0$ and $k^0(U)=\Hom(H_0(\CK(U)),\Z)\cong\Z$. The group $H_0(\CK(U))\cong\Z$ is generated by the class of any vertex $v\in\K_U$ (one exists by Lemma~\ref{lem:mesh}(b)), and $\varepsilon(v)=1$, so $[\varepsilon]$ generates $k^0(U)$.
\end{proof}

\begin{lemma}\label{lem:disjoint}
If $U=\bigsqcup_\alpha U_\alpha$ with each $U_\alpha$ open and each $\tau_{U_\alpha}$ an isomorphism, then $\tau_U$ is an isomorphism.
\end{lemma}
\begin{proof}
The index set is countable since $U$ is second countable. By \cite[Proposition~5.22]{FMMS}, the restrictions give an isomorphism $\HG^*(U)\cong\prod_\alpha\HG^*(U_\alpha)$, and Lemma~\ref{lem:comb-disjoint} gives $k^*(U)\cong\prod_\alpha k^*(U_\alpha)$. By naturality, $\tau_U$ corresponds to $\prod_\alpha\tau_{U_\alpha}$.
\end{proof}

%======================================================================
\section{A Bredon-type induction}\label{sec:bredon}
%======================================================================

The following principle is standard; it is often called Bredon's lemma, or the Mayer--Vietoris principle (induction on open sets). See \cite[Chapter~V]{Bre93}, where it is used in the proof of the de Rham theorem. We include a proof sketch to make the paper self-contained.

\begin{lemma}\label{lem:bredon}
Let $M$ be a second countable smooth $m$-manifold, and let $P$ be a property of open subsets of $M$ such that:
\begin{enumerate}[label=(\arabic*)]
\item $P(U)$ holds if $U=\emptyset$ or $U$ is diffeomorphic to $\R^m$;
\item if $P(U)$, $P(V)$ and $P(U\cap V)$ hold, then $P(U\cup V)$ holds;
\item if $\{U_\alpha\}$ are pairwise disjoint open sets with $P(U_\alpha)$ for all $\alpha$, then $P(\bigsqcup_\alpha U_\alpha)$ holds.
\end{enumerate}
Then $P(M)$ holds.
\end{lemma}

\begin{proof}[Proof sketch]
(i) Let $\Omega$ be the domain of a chart, identified with an open subset of $\R^m$. If $U_1,\dots,U_k\subset\Omega$ are convex open sets, then $P(U_1\cup\dots\cup U_k)$ holds. Indeed, by induction on $k$: convex open subsets of $\R^m$ are empty or diffeomorphic to $\R^m$, and $(U_1\cup\dots\cup U_k)\cap U_{k+1}=\bigcup_{i\le k}(U_i\cap U_{k+1})$ is again a union of $k$ convex open sets, so (2) applies.

(ii) Every open $\Omega'\subset\Omega$ satisfies $P$. Choose a proper smooth function $f\colon\Omega'\to[0,\infty)$. For each $k\ge0$ cover the compact set $f^{-1}([k,k+1])$ by finitely many convex open balls contained in $f^{-1}((k-\tfrac12,k+\tfrac32))$, and let $A_k$ be their union. Then $A_k\cap A_l=\emptyset$ for $|k-l|\ge2$, and the sets $A_k\cap A_{k+1}\subset f^{-1}((k+\tfrac12,k+\tfrac32))$ are pairwise disjoint. Each $A_k$ and each $A_k\cap A_{k+1}$ is a finite union of convex open sets, so satisfies $P$ by (i). By (3), $P$ holds for $A_{\rm ev}=\bigsqcup_kA_{2k}$, for $A_{\rm odd}=\bigsqcup_kA_{2k+1}$ and for $A_{\rm ev}\cap A_{\rm odd}=\bigsqcup_k(A_k\cap A_{k+1})$; by (2) it holds for $A_{\rm ev}\cup A_{\rm odd}=\Omega'$.

(iii) By induction on $k$, $P$ holds for every union $\Omega_1\cup\dots\cup\Omega_k$ of open sets each contained in a chart domain: $(\Omega_1\cup\dots\cup\Omega_k)\cap\Omega_{k+1}=\bigcup_{i\le k}(\Omega_i\cap\Omega_{k+1})$ is a union of $k$ such sets, and the case $k=1$ is (ii). Finally, repeat the argument of (ii) on $M$ itself with a proper smooth function $f\colon M\to[0,\infty)$, covering $f^{-1}([k,k+1])$ by finitely many chart domains contained in $f^{-1}((k-\tfrac12,k+\tfrac32))$; the sets $A_k$ and $A_k\cap A_{k+1}$ are then finite unions of open subsets of chart domains.
\end{proof}

\begin{theorem}\label{thm:allopen}
For every open $U\subset M$, $\tau_U\colon\HG^*(U)\to k^*(U)$ is an isomorphism. Equivalently, $I_U\colon H^*(C_{\Gamma\tr\K_U}(U))\to H^*(D^*(U))$ is an isomorphism.
\end{theorem}

\begin{proof}
Apply Lemma~\ref{lem:bredon} (with $M$ replaced by $U$) to the property ``$\tau_{U'}$ is an isomorphism in all degrees''. Condition (1) is Lemma~\ref{lem:euclid}, and (3) is Lemma~\ref{lem:disjoint}. For (2), by Proposition~\ref{prop:ladder}, $\tau$ maps the exact sequence \eqref{eq:MV-Gamma} \cite[Theorem~5.40]{FMMS} to the long exact sequence of Lemma~\ref{lem:strictMV} with $\delta_D$ replaced by $-\delta_D$, and all squares commute. Suppose $\tau_{U'}$, $\tau_{V'}$ and $\tau_{U'\cap V'}$ are isomorphisms in all degrees, and fix $q$. Write $A^r=\HG^r(U')\oplus\HG^r(V')$, $A^r_\cap=\HG^r(U'\cap V')$, $A^r_\cup=\HG^r(U'\cup V')$, and $B^r$, $B^r_\cap$, $B^r_\cup$ for the corresponding groups with $k^*$ in place of $\HG^*$. The relevant part of the ladder is the commutative diagram with exact rows
\[
\begin{array}{ccccccccc}
A^{q-1} & \xrightarrow{\ j\ } & A^{q-1}_\cap & \xrightarrow{\ \delta_\Gamma\ } & A^{q}_\cup & \xrightarrow{\ i\ } & A^{q} & \xrightarrow{\ j\ } & A^{q}_\cap\\[2pt]
\big\downarrow{\scriptstyle\tau\oplus\tau} & & \big\downarrow{\scriptstyle\tau} & & \big\downarrow{\scriptstyle\tau_{U'\cup V'}} & & \big\downarrow{\scriptstyle\tau\oplus\tau} & & \big\downarrow{\scriptstyle\tau}\\[2pt]
B^{q-1} & \xrightarrow{\ j_D\ } & B^{q-1}_\cap & \xrightarrow{\ -\delta_D\ } & B^{q}_\cup & \xrightarrow{\ i_D\ } & B^{q} & \xrightarrow{\ j_D\ } & B^{q}_\cap
\end{array}
\]
in which the four outer vertical maps are isomorphisms. By the five lemma, the middle map $\tau_{U'\cup V'}$ is an isomorphism in degree $q$. The second statement follows from Theorem~\ref{thm:transverse-qi}.
\end{proof}

%======================================================================
\section{Proof of the Main Theorem}\label{sec:main}
%======================================================================

\begin{proof}[Proof of the Main Theorem]
Take $U=M$, so that $\K_M=\K$. A $\K$-transverse precochain is in particular transverse to $X=X_0$, so there are inclusions of subcomplexes
\[
C^*_{\Gamma\tr\K}(M)\xrightarrow{\ \iota'\ }C^*_{\Gamma\tr X}(M)\subset\CG^*(M).
\]
Both $C^*_{\Gamma\tr\K}(M)$ and $C^*_{\Gamma\tr X}(M)$ include quasi-isomorphically into $\CG^*(M)$, by Theorem~\ref{thm:transverse-qi} and by \cite[Theorem~6.7]{FMMS} (or Theorem~\ref{thm:transverse-qi} for the family of cubes of $X$), so $\iota'$ is a quasi-isomorphism. At the chain level, for $W\in C^*_{\Gamma\tr\K}(M)$,
\[
I(\iota'W)=\pi_0\big(I_M(W)\big),
\]
since both sides assign to a face $F$ of $X$ the number $a(W\times_MF)$. On cohomology, $\iota'$ is an isomorphism, $I_M$ is an isomorphism by Theorem~\ref{thm:allopen}, and $\pi_0$ is an isomorphism by Lemma~\ref{lem:level0}. Therefore $I=\pi_0\circ I_M\circ(\iota')^{-1}$ is an isomorphism $H^i_{\Gamma\tr X}(M)\to H^i(X)$ for every $i$. Composing with the inverse of the isomorphism of \cite[Theorem~6.7]{FMMS} gives the last statement.
\end{proof}

\begin{remark}\label{rem:KS}
The proof uses neither \cite[Theorem~5.42]{FMMS} (and so not the Kreck--Singhof theorem \cite{KS10}), nor the surjectivity half of \cite[Theorem~6.19]{FMMS} and its ingredients \cite[Lemmas~6.26, 6.27]{FMMS}. What it shows directly is that, for every open subset $U$ of a smooth manifold, $\tau_U\colon\HG^*(U)\to k^*(U)$ is an isomorphism, and that these isomorphisms form a natural isomorphism of functors on the poset of open subsets (Theorem~\ref{thm:allopen}). Combined with Lemma~\ref{lem:homology}, which gives a natural isomorphism $H_*(\CK_*(U))\cong H_*(U;\Z)$ and hence, via the universal coefficient theorem, an abstract isomorphism $k^*(U)\cong H^*(U;\Z)$, it follows that $\HG^*(U)$ is abstractly isomorphic to $H^*(U;\Z)$. We do not claim here a natural isomorphism between $\HG^*(-)$ and singular cohomology: the splitting in the universal coefficient theorem is not natural, and we have not constructed a natural cochain-level comparison between $D^*(U)$ and singular cochains.
\end{remark}

\begin{remark}\label{rem:embeddings}
The definition of a smooth cubulation in \cite[Section~6.2]{FMMS} only requires the restriction of $h$ to each cube to be smooth, while some arguments of \cite[Section~6]{FMMS} use that cubes are embedded: for instance the identification of cubical with cellular chains in the proof of \cite[Theorem~6.4]{FMMS} refers to the ``embedding of a $k$-cube'', and the construction in \cite[Lemma~6.26]{FMMS} uses that the characteristic map is an embedding near the centres of faces. Since the faces of a cube of a cubical complex are pairwise distinct \cite[Definition~6.2]{FMMS}, each cube $I^d\to|X|$ is injective, and $h$ is a homeomorphism \cite[Section~6.2]{FMMS}; so each characteristic map $h_\sigma$ is an injective continuous map from a compact space to a Hausdorff space, hence automatically a topological embedding of $I^d$; what may fail is that $h_\sigma$ be a smooth embedding, or even an immersion. Our argument uses only that the characteristic maps are smooth and that $h$ is a homeomorphism, and never that $h_\sigma$ is a smooth embedding or an immersion: transversality to $h_\sigma$ is the condition on images of tangent spaces of \cite[Definition~2.12]{FMMS}, which makes sense for any smooth map, and Lemma~\ref{lem:homology} uses only the CW structure.
\end{remark}

\begin{remark}
\cite[Corollary~6.21]{FMMS} computes the cohomology of $\CG^*(M)\otimes G$ when $H_*(M)$ is finitely generated. As explained after its proof in \cite{FMMS}, finite generation is used there also to identify $\Hom(F_*,\Z)\otimes G$ with $\Hom(F_*,G)$; the Main Theorem does not remove that hypothesis, and we do not address coefficients here.
\end{remark}

\begin{remark}
The method is not specific to cubulations or to the particular intersection map of \cite{FMMS}. We expect that it applies with only notational changes to smooth triangulations, with barycentric subdivision in place of central subdivision, and more generally to other comparison maps defined by intersecting transverse geometric cochains with the cells of a subdividable cell structure, provided the geometric theory has a Mayer--Vietoris sequence of the kind in \cite[Theorem~5.40]{FMMS}. The two ingredients that need checking in such a setting are a moving lemma for the countable family of all subdivided cells (Proposition~\ref{prop:moving} is general in this respect) and the compatibility of cutting with transversality (Lemma~\ref{lem:cut-transverse}).
\end{remark}

%======================================================================
\appendix
\section{Independence of the connecting homomorphism}\label{app:536}
%======================================================================

In this appendix we give a short, self-contained proof that the connecting homomorphism $\delta_\Gamma$ of \cite[Definition~5.32]{FMMS} does not depend on the choice of separating function (\cite[Proposition~5.36]{FMMS}). Because Proposition~\ref{prop:ladder} relies essentially on evaluating $\delta_\Gamma$ with a separating function adapted to $\K$, it is convenient to record a direct argument here. Whereas the proof in \cite{FMMS} proceeds through a continuous function obtained from the Urysohn lemma whose smoothing with prescribed level sets is only sketched, the argument below avoids Urysohn-type constructions altogether: the two separating functions are joined by a smooth convex combination, and the resulting cobordism is cut out by a function on the target $M\times\R$, so that \cite[Corollary~4.55]{FMMS} applies directly. As in \cite[Section~5.2.3]{FMMS} we assume without loss of generality that $M=U\cup V$. For a separating function $\phi$ and $W\in\PC^k(U\cap V)$ with $\partial W\in Q^*(U\cap V)$, and for $p\in(-\tfrac12,\tfrac12)$ a regular value of $\phi$ and of $\phi r_W$, write
\[
W^p_\phi=\phi^{-1}(p)\times_MW\in\PC^{k+1}(M),
\]
a cocycle by \cite[Lemma~5.33]{FMMS}.

\begin{proposition}\label{prop:536}
Let $\phi_1,\phi_2$ be separating functions for $U$ and $V$, and let $W\in\PC^k(U\cap V)$ with $\partial W\in Q^*(U\cap V)$. Fix a smooth $\lambda\colon\R\to[0,1]$ with $\lambda=0$ on $(-\infty,\tfrac13]$ and $\lambda=1$ on $[\tfrac23,\infty)$, and put
\[
\Phi\colon M\times\R\to[-\tfrac12,\tfrac12],\qquad \Phi(x,t)=(1-\lambda(t))\,\phi_1(x)+\lambda(t)\,\phi_2(x).
\]
Let $p\in(-\tfrac12,\tfrac12)$ be a regular value of $\phi_1$, $\phi_2$, $\phi_1r_W$, $\phi_2r_W$, $\Phi$ and $\Phi\circ(r_W\times\id_\R)$ (on every stratum). Then $W^p_{\phi_1}$ and $W^p_{\phi_2}$ represent the same class in $\HG^{k+1}(M)$. By Sard's theorem, almost every $p$ satisfies the hypothesis.
\end{proposition}

\begin{proof}
Put $M'=M\times\R$, $U'=U\times\R$, $V'=V\times\R$, so $M'=U'\cup V'$ and $U'\cap V'=(U\cap V)\times\R$; let $\pr\colon M'\to M$ and $\psi\colon M'\to\R$ be the projections.

\emph{Step 1: a separating function on $M'$.} Since $\phi_1=\phi_2=-\tfrac12$ on $U-V$ and $\phi_1=\phi_2=\tfrac12$ on $V-U$, the convex combination $\Phi$ is a separating function for $U'$ and $V'$ in the sense of \cite[Definition~5.27]{FMMS}.

\emph{Step 2: the product cocycle.} Let $\hat W=r_W\times\id_\R\colon W\times\R\to U'\cap V'$, co-oriented by the rule of \cite[Convention~5.4]{FMMS} with $\R$ in place of $I$: if $(\beta_W,\beta_M)$ is the co-orientation of $r_W$ at $w$, then $(\beta_W\wedge\beta_\R,\beta_M\wedge\beta_\R)$ is that of $\hat W$ at $(w,t)$. It is proper, since $r_W$ is. By Lemma~\ref{lem:Q-stable}(b), $\partial\hat W=-(r_{\partial W}\times\id_\R)$ as co-oriented maps, where $r_{\partial W}\times\id_\R$ is co-oriented by the same rule (the sign is in any case immaterial below, since $Q^*$ is closed under negation). Since $\partial W\in Q^*(U\cap V)$ and $r_{\partial W}\times\id_\R$ is proper, Lemma~\ref{lem:Q-stable}(b) gives $\partial\hat W\in Q^*(U'\cap V')$.

\emph{Step 3: cutting by $\Phi$.} By Step~1 and the choice of $p$, \cite[Lemma~5.33]{FMMS} applies to $M'$, $U'$, $V'$, $\Phi$ and $\hat W$: the cut
\[
\hat W^p=\Phi^{-1}(p)\times_{M'}\hat W
\]
is an element of $\PC^{k+1}(M')$. Concretely, $\hat W^p=\{(w,t)\in W\times\R:\Phi(r_Ww,t)=p\}$; properness into $M'$ holds because $\Phi^{-1}(p)$ is closed in $M'$ and contained in $(U\cap V)\times\R$ (a sequence in the image converging to a point of $(U-V)\times\R$ would force $\Phi=-\tfrac12\ne p$ in the limit, and similarly for $(V-U)\times\R$). By \eqref{eq:cut-boundary}, $\partial(\hat W^p)=-(\partial\hat W)^p$, and $(\partial\hat W)^p\in Q^*$ by \cite[Corollary~4.55]{FMMS}, applied on $U'\cap V'$ to the function $\Phi-p$, which takes values in $(-1,1)$. This uses that the cutting function $\Phi\circ(r_W\times\id_\R)$ factors through the target $M'$.

\emph{Step 4: the ends.} On $M\times(-\infty,\tfrac13)$ we have $\Phi=\phi_1\circ\pr$, and on $M\times(\tfrac23,\infty)$ we have $\Phi=\phi_2\circ\pr$. Hence
\[
\hat W^p\cap\big(W\times(-\infty,\tfrac13)\big)=W^p_{\phi_1}\times(-\infty,\tfrac13),\qquad
\hat W^p\cap\big(W\times(\tfrac23,\infty)\big)=W^p_{\phi_2}\times(\tfrac23,\infty).
\]
The strata of $\hat W^p$ are the cuts of the strata $S^k(W)\times\R$ of $\hat W$ (proof of \cite[Lemma~5.38]{FMMS}), so near $t=0$ and $t=1$ they are products $S^k(W)^p_{\phi_i}\times(\text{interval})$. In particular $0$ and $1$ are regular values of $\psi$ and of $\psi\circ r_{\hat W^p}$ on every stratum.

\emph{Step 5: the cobordism.} By \cite[Lemma~4.50]{FMMS} applied to $\hat W^p\in\PC^*(M')$ and the function $\psi$, the precochain $Z=(\hat W^p)^{[0,1]}=\psi^{-1}([0,1])\times_{M'}\hat W^p$ lies in $\PC^*(M')$ and
\[
\partial Z=(\hat W^p)_0\sqcup-(\hat W^p)_1\sqcup(\partial\hat W^p)^{[0,1]},
\]
where $(\hat W^p)_s=\psi^{-1}(s)\times_{M'}\hat W^p$ is the cut at level $s$, co-oriented as in \cite[Lemma~4.48]{FMMS}. The last term is $\psi^{-1}([0,1])\times_{M'}(-(\partial\hat W)^p)$, which lies in $Q^*(M')$ by Step~3 and \cite[Lemma~4.32]{FMMS}.

\emph{Step 6: pushing down to $M$.} Co-orient the submersion $\pr\colon M'\to M$ by $(\beta_M\wedge\beta_\R,\beta_M)$. The composite $\pr\circ r_Z\colon Z\to M$ is proper, since $r_Z$ is proper with image in $M\times[0,1]$ and $\pr|_{M\times[0,1]}$ is proper. Composition with $\pr$ is compatible with boundaries (both $\partial(\pr\circ r_Z)$ and $\pr\circ\partial r_Z$ are $\pr\circ r_Z\circ i_{\partial Z}$ with the composite co-orientation, cf.\ \cite[Section~5.1.1]{FMMS} and \cite[Definition~3.24]{FMMS}). Each piece of $\partial Z$ in Step~5 is a closed part of $\partial Z$, so its composite with $\pr$ is again proper; hence by Lemma~\ref{lem:Q-stable}(a), applied with $f=\pr$ (which is not proper), $\pr$ maps the term $(\partial\hat W^p)^{[0,1]}\in Q^*(M')$ to an element $T\in Q^*(M)$. Hence, in $\PC^*(M)$,
\begin{equation}\label{eq:pushdown}
\partial(\pr Z)=\pr(\hat W^p)_0\sqcup-\pr(\hat W^p)_1\sqcup T,\qquad T\in Q^*(M).
\end{equation}

\emph{Step 7: identification of the ends.} By Step~4, the underlying map of $\pr(\hat W^p)_0$ is $\{(w,0):\phi_1(r_Ww)=p\}\to M$, $(w,0)\mapsto r_W(w)$, i.e.\ that of $W^p_{\phi_1}$; similarly $\pr(\hat W^p)_1$ has the underlying map of $W^p_{\phi_2}$. We compare co-orientations at a point of the top stratum, using that a co-orientation is a pair of local orientations up to simultaneous sign, that composition is $(\beta_A,\beta_B)*(\beta_B,\beta_C)=(\beta_A,\beta_C)$, and that a cut $\phi^{-1}(p)\times_M W\to W$ carries the normal co-orientation $(\beta_P,\beta_P\wedge\nu)$ with $d(\phi r_W)(\nu)>0$ \cite[Proposition~3.54, Example~3.55]{FMMS}. Let $s\in\{0,1\}$ and $\phi=\phi_{s+1}$. If $(\beta_P,\beta_M)$ is the co-orientation of $W^p_\phi$, with $\beta_P\wedge\nu=\beta_W$, then near $t=s$:
\begin{itemize}
\item $\hat W^p\to M'$ has co-orientation $(-\beta_P\wedge\beta_\R,\ \beta_M\wedge\beta_\R)$, since $(-\beta_P\wedge\beta_\R)\wedge\nu=\beta_W\wedge\beta_\R$;
\item $(\hat W^p)_s\to\hat W^p$ has co-orientation $(\beta_P,\beta_P\wedge\beta_\R)=(-\beta_P,-\beta_P\wedge\beta_\R)$, so $(\hat W^p)_s\to M'$ has co-orientation $(-\beta_P,\beta_M\wedge\beta_\R)$;
\item composing with $\pr$ gives $(-\beta_P,\beta_M)$.
\end{itemize}
Thus $\pr(\hat W^p)_s=\varepsilon\,W^p_{\phi_{s+1}}$ with $\varepsilon=-1$. What matters is only that $\varepsilon$ is the same for $s=0$ and $s=1$: near $t=s$ all the data are the product of $(W,\phi_{s+1})$ with $\R$, and every convention involved is invariant under translation in $\R$, so the computation is literally the same at both ends. Substituting into \eqref{eq:pushdown},
\[
W^p_{\phi_1}-W^p_{\phi_2}=\varepsilon\,\partial(\pr Z)\quad\text{in }\CG^{k+1}(M),
\]
so $W^p_{\phi_1}$ and $W^p_{\phi_2}$ are cohomologous. The final assertion holds because only countably many maps from manifolds without boundary are involved (the strata of $W$ and of $W\times\R$, together with $M$ and $M'$), and the complement of the regular values of each has measure zero.
\end{proof}

\begin{corollary}[{\cite[Proposition~5.36]{FMMS}}]\label{cor:536}
The class $\delta_\Gamma[W]=[-W^0]\in\HG^{k+1}(U\cup V)$ depends neither on the representative cocycle $W$ nor on the separating function.
\end{corollary}

\begin{proof}
Let $W_1,W_2$ be cohomologous cocycles in $\PC^k(U\cap V)$, separated by $\phi_1$ and $\phi_2$ respectively. Choose $p\in(-\tfrac12,\tfrac12)$ that is a regular value of $\phi_i$ and $\phi_ir_{W_j}$ for $i,j\in\{1,2\}$, and satisfies the hypothesis of Proposition~\ref{prop:536} for $W_1$; almost every $p$ does. Then, writing $\sim$ for ``cohomologous in $M$'',
\[
(W_1)^0_{\phi_1}\sim(W_1)^p_{\phi_1}\sim(W_1)^p_{\phi_2}\sim(W_2)^p_{\phi_2}\sim(W_2)^0_{\phi_2},
\]
by \cite[Lemma~5.34]{FMMS}, Proposition~\ref{prop:536}, \cite[Lemma~5.35]{FMMS} (with the fixed function $\phi_2$), and \cite[Lemma~5.34]{FMMS} again.
\end{proof}


\begin{thebibliography}{FMMS26}

\bibitem[Bre93]{Bre93}
G.~E. Bredon, \emph{Topology and Geometry}, Graduate Texts in Mathematics, vol.~139, Springer-Verlag, New York, 1993.

\bibitem[FMMS]{FMMS}
G.~Friedman, A.~M. Medina-Mardones, and D.~Sinha, \emph{Foundations of geometric cohomology: from co-orientations to product structures}, preprint, arXiv:2212.07482, 2022; version~3, 2026.

\bibitem[FMMS26]{FMMS26}
G.~Friedman, A.~M. Medina-Mardones, and D.~Sinha, \emph{Flowing from intersection product to cup product}, J. Topol. Anal. \textbf{18} (2026), no.~2, 479--522.

\bibitem[GP74]{GP74}
V.~Guillemin and A.~Pollack, \emph{Differential Topology}, Prentice-Hall, Englewood Cliffs, N.J., 1974.

\bibitem[Kre10]{Kre10}
M.~Kreck, \emph{Differential Algebraic Topology: From Stratifolds to Exotic Spheres}, Graduate Studies in Mathematics, vol.~110, American Mathematical Society, Providence, RI, 2010.

\bibitem[KS10]{KS10}
M.~Kreck and W.~Singhof, \emph{Homology and cohomology theories on manifolds}, M\"unster J. Math. \textbf{3} (2010), 1--9.

\bibitem[Lip14]{Lip14}
M.~Lipyanskiy, \emph{Geometric homology}, preprint, arXiv:1409.1121, 2014.

\bibitem[Mun84]{Mun84}
J.~R. Munkres, \emph{Elements of Algebraic Topology}, Addison-Wesley, Menlo Park, CA, 1984.

\end{thebibliography}
\end{document}